\documentclass[11pt]{article}
\usepackage[a4paper,margin=2.5cm]{geometry}
\usepackage[T1]{fontenc}
\usepackage{lmodern}
\usepackage{amsmath,amsthm}
\usepackage{graphicx}
\usepackage[hidelinks]{hyperref}

\newcommand{\DD}{D_d}
\newcommand{\mult}[2]{\binom{#1}{#2}}

\newtheorem{theorem}{Theorem}[section]
\newtheorem{conjecture}[theorem]{Conjecture}

\title{The bivariate Bernstein collocation matrix\\ of degree $24$ is not a P-matrix}
\author{Jan Gro\v{s}elj\thanks{Faculty of Mathematics and Physics, University of Ljubljana, Jadranska 19, 1000 Ljubljana, Slovenia, and Institute of Mathematics, Physics and Mechanics, Jadranska 19, 1000 Ljubljana, Slovenia. E-mail: \texttt{jan.groselj@fmf.uni-lj.si}}}
\date{}

\begin{document}
\maketitle

\begin{abstract}
The collocation matrix of the bivariate Bernstein polynomials of degree $d$ at the domain points of a triangle is conjectured to have only nonsingular principal submatrices, and, in a stronger form, only positive principal minors. The stronger form has been proved for every degree up to $20$ and shown to fail for degree $41$. We present a set of $106$ domain points of degree $24$, invariant under the permutations of the barycentric coordinates, for which the principal minor is negative, and we state the exact value of this minor. The conjectured nonsingularity remains open.
\end{abstract}

{\raggedright\noindent\textbf{Keywords:} Bernstein polynomials, collocation matrix, domain points, principal minors, \mbox{P-matrix}, polynomial interpolation.\par}


\section{Introduction}\label{sec:intro}

Let $d\ge1$, and let $\DD$ denote the set of triples $q=(q_1,q_2,q_3)$ of nonnegative integers with $q_1+q_2+q_3=d$, which we call domain points. Let $T$ be a nondegenerate triangle in the plane. For $q\in\DD$, the Bernstein polynomial $B_q$ of degree $d$ is given in the barycentric coordinates $\tau=(\tau_1,\tau_2,\tau_3)$ with respect to $T$ by
\begin{equation*}
  B_q(\tau)=\mult{d}{q}\,\tau_1^{q_1}\tau_2^{q_2}\tau_3^{q_3},\qquad \mult{d}{q}=\frac{d!}{q_1!\,q_2!\,q_3!},
\end{equation*}
with the convention $0^0=1$. For $p\in\DD$, let $\xi_p$ denote the point of $T$ with the barycentric coordinates $p/d$. The collocation matrix of degree $d$ is $M=(B_q(\xi_p))_{p,q\in\DD}$. For a nonempty set $\Gamma\subseteq\DD$, let $M[\Gamma]$ denote the principal submatrix of $M$ with the rows and columns indexed by $\Gamma$.

The matrix $M[\Gamma]$ is nonsingular if and only if every assignment of values at the points $\xi_p$ with $p\in\Gamma$ is interpolated by exactly one polynomial in the span of the Bernstein polynomials $B_q$ with $q\in\Gamma$. The following conjecture is recorded as Conjecture~2.22 in \cite{LaiSchumaker}, stated there as nonsingularity of $M[\Gamma]$. The positivity refinement appears in the discussion following it.

\begin{conjecture}\label{conj:schumaker}
For every $d\ge1$ and every nonempty set $\Gamma\subseteq\DD$, the matrix $M[\Gamma]$ is nonsingular. Moreover, $\det M[\Gamma]>0$.
\end{conjecture}

We refer to the first statement as the weak form and to the second statement as the strong form of the conjecture. The strong form asserts that $M$ is a P-matrix, that is, a matrix all of whose principal minors are positive.

The strong form was proved for $d\le17$ in \cite[Theorem~2]{JaklicKanduc} and for $d\le20$ in \cite[Proposition~5]{Foucart}. For every degree, the strong form is known for several families of sets with a particular structure \cite[Theorem~4]{JaklicKanduc} and for all sets with at most three elements \cite[Theorem~1]{Floater}. The strong form fails for $d=41$, as shown in \cite[Theorem~2.1]{WuDeng} with a set of $758$ domain points.

In this note, we show that the strong form of Conjecture~\ref{conj:schumaker} fails for $d=24$. Section~\ref{sec:set} presents a set $\Gamma$ of $106$ domain points with $\det M[\Gamma]<0$ and states the exact value of the minor. Section~\ref{sec:remarks} collects consequences and remarks.

\section{A counterexample of degree 24}\label{sec:set}

For $p,q\in\DD$, write $p^q=p_1^{q_1}p_2^{q_2}p_3^{q_3}$, so that $B_q(\xi_p)=d^{-d}\mult{d}{q}\,p^q$. For a set $\Gamma\subseteq\DD$, let $N[\Gamma]=(p^q)_{p,q\in\Gamma}$. This is a matrix of nonnegative integers, and
\begin{equation}\label{eq:MN}
  \det M[\Gamma]=d^{-d|\Gamma|}\,\prod_{q\in\Gamma}\mult{d}{q}\,\det N[\Gamma],
\end{equation}
see \cite[equation~(2)]{JaklicKanduc}.

\begin{figure}[t]
\centering
\includegraphics[scale=0.8]{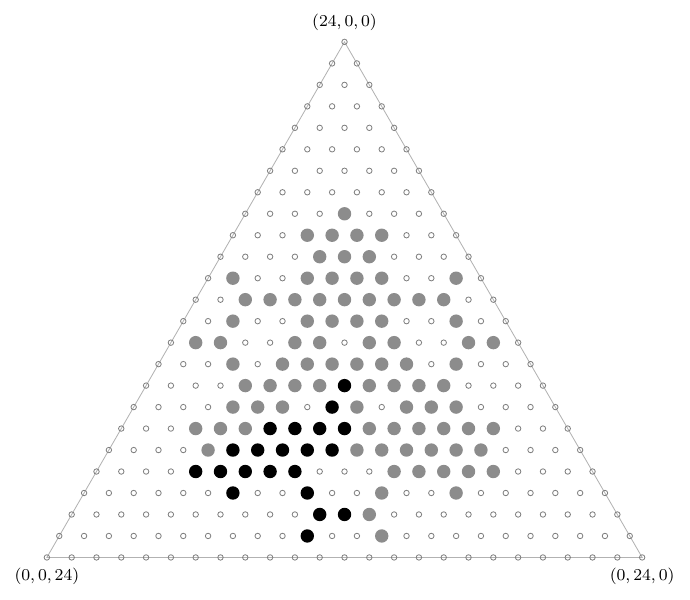}
\caption{The domain points of degree $24$. The points of the set $\Gamma$ are drawn as filled disks, the points \eqref{eq:theta} in black and their other permutations in gray.}\label{fig:set}
\end{figure}

Let $d=24$, and let $\Gamma$ be the set of all permutations of the $21$ domain points
\begin{equation}\label{eq:theta}
\begin{gathered}
  (1,10,13),\ (2,10,12),\ (2,11,11),\ (3,6,15),\ (3,9,12),\ (4,4,16),\ (4,5,15),\\
  (4,6,14),\ (4,7,13),\ (4,8,12),\ (5,5,14),\ (5,6,13),\ (5,7,12),\ (5,8,11),\\
  (5,9,10),\ (6,6,12),\ (6,7,11),\ (6,8,10),\ (6,9,9),\ (7,8,9),\ (8,8,8).
\end{gathered}
\end{equation}
Fifteen of these points have six distinct permutations, five have three, and one has a single permutation, so $\Gamma$ has $106$ elements. The set is shown in Figure~\ref{fig:set}.

\begin{theorem}\label{thm:main}
Let $d=24$, and let $\Gamma$ be the set of all permutations of the points \eqref{eq:theta}. Then
\begin{equation*}
  2^{4672}\,3^{1301}\,\det M[\Gamma]=-\,5^{369}\,7^{246}\,11^{187}\,13^{102}\,17^{106}\,19^{107}\,23^{106}\,r,
\end{equation*}
where $r$ is the positive integer with $457$ decimal digits
\begin{equation*}
\begin{aligned}
  r={}&6259476355\,2912474237\,4310981261\,0864032244\,9634199592\,6790220353 \\
  &7941076908\,9661945473\,0960073601\,6209924933\,5871077685\,0420975879 \\
  &9614319180\,4088507806\,0999778655\,4857399939\,3433351401\,5217681603 \\
  &7034701961\,3069110703\,0371726404\,5079886446\,8288401391\,6769071709 \\
  &1807853632\,5756542208\,9658325267\,0357309704\,8434255076\,8619716345 \\
  &1971248404\,2974493646\,6394955287\,1415256954\,3563487893\,5010358414 \\
  &1501707493\,2450369010\,1196776429\,0322813623\,8819480528\,0757182923 \\
  &4319035705\,0842364301\,2021613166\,5853491.
\end{aligned}
\end{equation*}
In particular, $\det M[\Gamma]<0$.
\end{theorem}

\begin{proof}
The matrix $N[\Gamma]$ has order $106$, and its entries are positive integers with at most $25$ decimal digits. Evaluating its determinant in exact integer arithmetic gives
\begin{equation*}
  \det N[\Gamma]=-\,2^{2518}\,3^{1065}\,5^{332}\,7^{138}\,11^{62}\,13^{38}\,19\,r.
\end{equation*}
Moreover,
\begin{equation*}
  \prod_{q\in\Gamma}\mult{24}{q}=2^{442}\,3^{178}\,5^{37}\,7^{108}\,11^{125}\,13^{64}\,(17\cdot19\cdot23)^{106},\qquad 24^{24\cdot106}=2^{7632}\,3^{2544}.
\end{equation*}
The statement follows from \eqref{eq:MN}.
\end{proof}

\section{Remarks}\label{sec:remarks}

By Theorem~\ref{thm:main}, the collocation matrix of degree $24$ is not a P-matrix. The set $\Gamma$ is also a counterexample to \cite[Conjectures~5 and~6]{JaklicKanduc} for $d=24$. Like the set in \cite{WuDeng}, the set $\Gamma$ is a counterexample to \cite[Conjecture~3]{Floater} when regarded as a set of points of $[1,\infty)^3$.

The weak form of Conjecture~\ref{conj:schumaker} is not affected by Theorem~\ref{thm:main}, since the matrix $M[\Gamma]$ is nonsingular. The weak form, the smallest degree for which the strong form fails, and the degrees greater than $24$ remain the subject of research.

\section*{Acknowledgments}

The research reported in this note was partially supported by the research program P1-0294 of the Slovenian Research and Innovation Agency (ARIS). The computer search for the counterexample was assisted by AI tools.

\bibliographystyle{abbrv}
\bibliography{references}

\end{document}